\documentclass[11pt]{article}
\usepackage[margin=1in]{geometry}
\usepackage{amsmath,amssymb,amsthm,mathtools}
\usepackage{xcolor}

\newcommand{\bysame}{N.~Weaver} 
\usepackage{hyperref}

\DeclareMathOperator{\Hom}{Hom}
\DeclareMathOperator{\Herm}{Herm}
\DeclareMathOperator{\Gr}{Gr}
\DeclareMathOperator{\Ker}{Ker}
\DeclareMathOperator{\rank}{rank}
\DeclareMathOperator{\Range}{Range}
\DeclareMathOperator{\Span}{span}
\DeclareMathOperator{\Tr}{Tr}
\DeclareMathOperator{\Ann}{Ann}

\newtheorem{theorem}{Theorem}
\newtheorem{lemma}[theorem]{Lemma}

\newtheorem{claim}[theorem]{Claim}
\newtheorem{definition}[theorem]{Definition}
\newtheorem{remark}[theorem]{Remark}

\newcommand{\C}{\mathbb{C}}
\newcommand{\R}{\mathbb{R}}
\newcommand{\Mn}{M_n(\C)}
\newcommand{\Tup}{T^{\uparrow}}

\title{Upper Quantum Tur\'an Numbers}
\author{Abdulrahman Sahmoud\\[2pt]
{\small Department of Mathematics, California State University, Los Angeles}\\[2pt]
{\small \texttt{asahmou@calstatela.edu}}}
\date{}
\begin{document}

\maketitle

\begin{abstract}
Operator systems are exactly the noncommutative confusability graphs of quantum channels, and a quantum clique is a code space on which zero-error correction is impossible. A quantum $k$-clique of an operator system $V\subseteq M_n(\mathbb{C})$ is a rank-$k$ projection $P$ with $PVP=PM_n(\mathbb{C})P$. Weaver defined the upper quantum Tur\'an number $T^{\uparrow}(n,k)$, the largest dimension of an operator system in $M_n(\mathbb{C})$ with no quantum $(k+1)$-clique, and showed $2(k-1)n-(k-1)^2+3 \le T^{\uparrow}(n,k) < 16(k+1)^8 n$. Our main result computes $T^{\uparrow}(n,k)$ exactly in every nontrivial case: $T^{\uparrow}(n,k)=2(k-1)n-(k-1)^2+3$ for all $n\ge 3$ and $1\le k\le n-2$. Together with the case $k=n-1$, this shows that Weaver's lower bound is attained for every $1\le k\le n-1$. Passing to the Hermitian part $W$ of $V^{\perp}$, the absence of a quantum $(n-q)$-clique becomes the condition that every $q$-dimensional subspace of $\mathbb{C}^n$ is annihilated by a nonzero element of $W$. We bound $\dim W$ from below using a semialgebraic stratification of the incidence set $\{(H,K): HK=0\}$, Sard's theorem, and a second-order analysis along curves through a regular point.
\end{abstract}

{\renewcommand{\thefootnote}{}}

\section{Introduction}

Let $\Phi(\rho)=\sum_i E_i\rho E_i^*$ be a quantum channel with Kraus operators $E_i\in\Mn$. Duan, Severini and Winter \cite{dsw2013} associate to $\Phi$ its \emph{noncommutative confusability graph} $V=\Span\{E_i^*E_j\}$, which is an \emph{operator system}: a complex linear subspace $V\subseteq\Mn$ with $I_n\in V$ and $V^*=V$. They also show that every operator system in $\Mn$ arises this way from some quantum channel. Weaver \cite{weaver2017,weaver2019} introduced quantum cliques and anticliques of operator systems, together with the quantum Tur\'an numbers studied here. A code space that can be perfectly error corrected is one satisfying the Knill--Laflamme conditions \cite{kl1997}: if $P$ is the orthogonal projection onto the code space, then there are scalars $\lambda_{ij}\in\C$ with
\[
P E_i^* E_j P = \lambda_{ij} P \qquad \text{for all } i,j.
\]
Equivalently, $PAP\in\C P$ for every $A\in V$, so $\dim PVP = 1$, which says exactly that $P$ is a quantum anticlique of $V$ (Definition~\ref{def:anticlique}); at the other extreme, a quantum clique is a code space on which zero-error correction is impossible.

\begin{definition}[Quantum clique]  
An orthogonal projection $P$ of rank $k$ is a \emph{quantum $k$-clique} for $V$ if
\[
PVP = P\,\Mn\,P \;\cong\; M_k(\C).
\]
\end{definition}

Since $PVP\subseteq P\Mn P$ and $\dim_\C P\Mn P = k^2$, the projection $P$ is a quantum $k$-clique exactly when $\dim_\C PVP = k^2$.

\begin{definition}[Quantum anticlique]\label{def:anticlique}
An orthogonal projection $P$ of rank $k$ is a \emph{quantum $k$-anticlique} for $V$ if
\[
PVP = \C P,
\]
that is, $\dim PVP = 1$.
\end{definition}

\begin{definition}[Upper quantum Tur\'an number]
\[
\begin{aligned}
\Tup(n,k) := \max\{\dim V :{}& V \subseteq \Mn \text{ is an operator system } \text{with no quantum $(k+1)$-clique}\}.
\end{aligned}
\]
\end{definition}

\noindent Weaver gave lower and upper bounds for $\Tup(n,k)$ \cite[Corollary~3.8]{weaver2019}:
\[
2(k-1)n-(k-1)^2+3 \;\le\; \Tup(n,k) \;<\; 16(k+1)^8\,n.
\]
The lower bound comes from the operator system $V_Q=\{A\in\Mn : QAQ\in\C Q\}$, where $Q$ is an orthogonal projection of rank $n-k+1$. It has dimension $2(k-1)n-(k-1)^2+1$, and no two-dimensional extension of it has a quantum $(k+1)$-clique \cite[Proposition~3.2, Corollary~3.3]{weaver2019}.

For $k=1$ the value is already known: Weaver showed that $\Tup(n,1)=3$ for every $n\ge 2$ \cite[Theorem~3.1]{weaver2019}, using \cite[Theorem~3.3]{weaver2017}. Theorem~\ref{thm:main} below recovers this value at $k=1$. Our main result computes $\Tup(n,k)$ exactly in every nontrivial case, showing that Weaver's lower bound is attained for every $1\le k\le n-1$ (the case $k=n-1$ is Remark~\ref{rem:trivial}). Writing $q = n-k-1$, we prove:

\begin{theorem}\label{thm:main}
Let $n\ge 3$ and $1\le k\le n-2$, and write $q=n-k-1$, so that $1\le q\le n-2$. Then
\[
\Tup(n,\,n-q-1) = n^2 - (q^2 + 4q + 1) = 2(k-1)n-(k-1)^2+3.
\]
\end{theorem}

\begin{remark}[Notation check]
The second argument of $\Tup$ is one less than the forbidden clique size, while $q$ is the codimension of the forbidden clique. So ``no quantum $(n-q)$-clique'' concerns $\Tup(n,n-q-1)$, not $\Tup(n,n-q)$. Substituting $k=n-q-1$, Weaver's bounds read
\[
n^2-q^2-4q-1 \;\le\; \Tup(n,n-q-1) \;<\; 16(n-q)^8\,n.
\]
\end{remark}

\begin{remark}[The trivial cases]\label{rem:trivial}
The remaining values of $k$ carry no content.
\begin{itemize}
    \item $k=0$: since $I_n\in V$, every rank-one projection $P$ satisfies $PVP=\C P=P\Mn P$, so every operator system has quantum $1$-cliques.
    \item $k\ge n$: a quantum $(k+1)$-clique would be a projection of rank $k+1>n$, so no operator system has one, and $\Tup(n,k)=n^2$, attained by $V=\Mn$.
    \item $k=n-1$ (that is, $q=0$): the only rank-$n$ projection is $I_n$, and $I_n$ is a quantum $n$-clique exactly when $V=\Mn$. So $\Tup(n,n-1)=n^2-1$, which agrees with the formula of Theorem~\ref{thm:main} at $q=0$.
\end{itemize}
\end{remark}

\subsection{Comparison with the classical Tur\'an problem}
The quantum problem differs from the classical one in two ways. First, for fixed $k$ the classical Tur\'an number, the maximum number of edges of a graph on $n$ vertices with no $(k+1)$-clique, grows quadratically in $n$: it is at most $\left(1-\frac{1}{k}\right)\frac{n^2}{2}$, with equality when $k$ divides $n$, attained by the Tur\'an graph \cite{turan1941}. By contrast, Theorem~\ref{thm:main} shows that $\Tup(n,k)$ grows linearly in $n$ for fixed $k$.

Second, classically there is only one Tur\'an number. Taking edge complements turns a graph with no $(k+1)$-clique into a graph with no $(k+1)$-anticlique. Operator systems have no such symmetry between quantum cliques and quantum anticliques. Weaver therefore introduced two numbers \cite{weaver2019}: the upper quantum Tur\'an number $\Tup(n,k)$ studied here, and the lower quantum Tur\'an number $T^{\downarrow}(n,k)$, the smallest dimension of an operator system in $\Mn$ with no quantum $(k+1)$-anticlique. Neither number determines the other.

\subsection{Relationship to matrix spaces}
Our approach is related to the theory of locally linearly dependent (LLD) operator spaces. An operator space is locally linearly dependent if every vector is annihilated by some nonzero operator in the space. A classical result of Brešar and Šemrl \cite{bresar1999} establishes a relationship between the dimension \(d\) of an LLD operator space over an infinite field and its minimum nonzero rank \(r_{\min}\), namely \(d\geq r_{\min}+1\). Our annihilation condition generalizes local linear dependence by requiring that every \(q\)-dimensional subspace be annihilated by some nonzero operator in the space. Under the additional assumptions of Hermiticity and tracelessness, we establish a stronger dimension bound that incorporates both the minimum rank of an annihilating operator and the dimension \(q\) of the annihilated subspace (Theorem~\ref{thm:annbound}), yielding a sharp lower bound on the dimension of the operator space.

\subsection{Proof overview}

The proof proceeds as follows.
\begin{enumerate}
    \item We construct $W=\Herm(V^\perp)$ from the operator system $V$ and reformulate the absence of a quantum $(n-q)$-clique as the annihilation condition on the Grassmannian. This reduces the problem to establishing a lower bound on $\dim W$.
    \item We construct an incidence variety using the witness pairs $(H,K) \in W \times \Gr(q,n)$ that certify that $W$ satisfies the annihilation condition. We find a smooth manifold $U$ in the incidence variety using a finite semialgebraic stratification argument.
    \item We use Sard's theorem to find a regular pair $(H,K) \in U$ with a surjective differential of the projection onto $\Gr(q,n)$.
    \item We establish a lower bound on the dimension of the kernel of a compression on $W$ (Section~\ref{sec:ker}).
    \item Differentiating the incidence relation twice along the lifted curves shows that the compression has full range (Sections~\ref{sec:range} and~\ref{sec:SA}).
    \item Rank--nullity gives the required lower bound (Section~\ref{sec:conclusion}).
\end{enumerate}

\section{Preliminaries}

\subsection{Smooth manifolds, tangent vectors, and differentials}
We use the standard notions of smooth manifolds, tangent spaces, differentials, regular and critical points, and Sard's theorem; see \cite[Chapters 1--3, 8, and 10]{lee2003}.

For the proof, a tangent vector $v \in T_xX$ to a smooth manifold $X$ may be understood as the velocity at $t=0$ of a smooth curve
\[
x(t) \in X, \qquad x(0)=x, \qquad x'(0)=v.
\]
More precisely, two curves through $x$ represent the same tangent vector when their derivatives at $t=0$ in local coordinates agree. This curve description is especially useful here because the incidence relation can be differentiated along a curve.

If $E$ is a finite-dimensional real vector space, then every tangent space $T_xE$ is canonically identified with $E$: the vector $v \in E$ is represented by the curve $x+tv$. In particular,
\begin{equation}\label{eq:tangent-W}
T_H W = W
\qquad (H \in W).
\end{equation}

As a linear subspace of $\Herm(\mathbb{C}^n)$, the space $W$ is also a smooth real algebraic manifold. Likewise, tangent vectors to a product
$X \times Y$ are pairs:
\[
T_{(x,y)}(X \times Y)
\cong T_xX \times T_yY.
\]

If $f:X \to Y$ is smooth, its differential at $x$
is the linear map
\[
df_x : T_xX \longrightarrow T_{f(x)}Y.
\]
In the curve model, if $v=x'(0)$, then
\begin{equation}\label{eq:differential-curve}
df_x(v) = \left.\frac{d}{dt}\right|_{t=0}f(x(t)).
\end{equation}
Thus a differential records how the map transforms first-order velocities.

\begin{definition}[Regular point and regular value]
Let $f:X\to Y$ be a smooth map between smooth manifolds. A point $x\in X$ is a \emph{regular point} of $f$ if $df_x : T_xX \to T_{f(x)}Y$ is surjective; otherwise $x$ is a \emph{critical point}. A point $y\in Y$ is a \emph{regular value} of $f$ if every $x\in f^{-1}(y)$ is a regular point; otherwise $y$ is a \emph{critical value}.
\end{definition}

\subsection{Grassmannians and tangent vectors}\label{sec:grass}

Write $\Gr(q,n)$ for the complex Grassmannian of $q$-dimensional complex subspaces of $\mathbb{C}^n$. It is a compact smooth real algebraic manifold of real dimension
\[
\dim_{\mathbb{R}}\Gr(q,n)
= 2q(n-q).
\]
It may be represented by orthogonal projectors:
\[
\Gr(q,n)
\cong
\left\{
P \in \Herm(\mathbb{C}^n):
P^2=P,\ \Tr(P)=q
\right\}.
\]
The equations on the right are polynomial equations in the real and imaginary parts of the entries of $P$.

Fix $K \in \Gr(q,n)$.
By the standard graph chart for the Grassmannian, every plane sufficiently near $K$ is uniquely the graph $ \{u+Au:u\in K\} $ of a linear map $A:K\to K^\perp$.
This is a smooth coordinate chart centered at $K$;
see \cite[Example~1.24]{lee2003}, where it is done over $\R$; the construction over $\C$ is identical. In particular, it identifies
\begin{equation}\label{eq:tangent-grassmannian}
T_K\Gr(q,n) \cong
\Hom_{\mathbb{C}}(K,K^\perp),
\end{equation}
where the space on the right has complex dimension $q(n-q)$ and real dimension $2q(n-q)$.
We will use this chart explicitly in Section~\ref{sec:dimW}.

If $K(t)$ is a smooth curve in the Grassmannian, write $K'(t)$ for its velocity.
When $K(0)=K$, set
\[
K' := K'(0)
\in T_K\Gr(q,n).
\]
Under \eqref{eq:tangent-grassmannian}, $K'$ is identified with a linear map $K\to K^\perp$.
Thus $K'$ will always denote the initial velocity $K'(0)$ of the moving plane $K(t)$.
The graph chart also gives the following fact: for each $u\in K$, there is a smooth curve $u(t)\in K(t)$ such that
\[
u(0)=u, \qquad u'(0)=K'u.
\]

\subsection{Semialgebraic sets and stratification}\label{sec:semialg}

A real algebraic set is the common zero set of finitely many real polynomials. For example, the set of matrices of rank at most $r$ is algebraic: it is defined by the vanishing of every $(r+1)\times(r+1)$ minor.
When matrices have complex entries, their real and imaginary parts are used as real coordinates.

A subset of a finite-dimensional real vector space is semialgebraic if it can be described by finitely many polynomial equalities and inequalities, joined by finite Boolean operations.
Thus every algebraic set is semialgebraic, while a nonvanishing condition such as ``at least one $r\times r$ minor is nonzero'' is semialgebraic but need not be algebraic.
We use the following standard facts from \cite{bochnak1998}.

\begin{enumerate}
    \item\label{fact:image} The image of a semialgebraic set under a polynomial map is semialgebraic.
    \item\label{fact:strat} A semialgebraic set admits a finite disjoint stratification into smooth semialgebraic manifolds.
    \item\label{fact:union} The dimension of a finite union is the maximum of the dimensions of its members.
    \item\label{fact:measure} A full-dimensional semialgebraic subset of a smooth manifold has nonempty interior and hence positive manifold measure.
\end{enumerate}
These facts allow us to decompose an incidence set that may not itself be a smooth manifold into smooth strata and apply differential topology separately on those strata.

\section{Proof of the main theorem}\label{sec:proof}

\subsection{Setup}

\noindent\emph{Proof.} Equip $\Mn$ with the Hilbert--Schmidt inner product $\langle A, B\rangle_{HS} = \Tr(A^*B)$, and set
\[
W := \Herm(V^\perp).
\]
Since $V^*=V$ we also have $(V^\perp)^*=V^\perp$, so $V^\perp = W\oplus iW$ and $\dim_\C V^\perp=\dim_\R W$. Hence
\begin{equation}\label{eq:dimV}
\dim_\C V = n^2-\dim_\R W.
\end{equation}
Since $I_n \in V$, every $H \in W$ is traceless. In particular every nonzero $H \in W$ has $\rank H \ge 2$.
\begin{definition}[$q$-annihilation]
$W$ satisfies the \emph{$q$-annihilation condition}, written $\Ann_q(W)$, if
\[
\forall K \in \Gr(q,n)\ \ \exists\, 0 \neq H \in W \ \text{such that}\ K \subseteq \Ker H.
\]
\end{definition}

\begin{claim}\label{claim:clique}
If $\Ann_q(W)$ fails, then $V$ has a quantum $(n-q)$-clique.
\end{claim}

\begin{proof}
Since $\Ann_q(W)$ fails, there is $K \in \Gr(q,n)$ with $K \not\subseteq \Ker H$ for every $0 \ne H \in W$. Let $Q$ be the orthogonal projector onto $K$ and let $P = I - Q$. For every Hermitian $A$,
\[
PAP = A \iff AQ = 0.
\]
Indeed, if $PAP = A$ then $AQ = PAPQ = 0$ because $PQ = 0$. Conversely, if $AQ = 0$ then $QA = (AQ)^* = 0$, so $A = (P+Q)A(P+Q) = PAP$.
By the choice of $K$, $AQ \neq 0$ for every $0 \neq A \in W$. Therefore
\begin{equation}\label{eq:PAP-W}
A \in W \text{ and } PAP = A \implies A = 0.
\end{equation}
We show $PVP = P\Mn P$ by showing $(PVP)^\perp \cap P\Mn P = \{0\}$.

\smallskip
\noindent\emph{Step 1: $(PVP)^\perp \cap P\Mn P = V^\perp \cap P\Mn P$.}
If $A \in (PVP)^\perp \cap P\Mn P$, then $A = PAP$ and
\[
0 = \langle A, PVP\rangle = \langle PAP, V\rangle = \langle A, V\rangle,
\]
so $A \in V^\perp$. Conversely, if $A \in V^\perp \cap P\Mn P$, then $A = PAP$ and
\[
0 = \langle A, V\rangle = \langle PAP, V\rangle = \langle PAP, PVP\rangle = \langle A, PVP\rangle,
\]
so $A \in (PVP)^\perp$.

\smallskip
\noindent\emph{Step 2: $V^\perp \cap P\Mn P = \{0\}$.}
Let $A \in V^\perp \cap P\Mn P$ and write $A = H_1 + iH_2$ with
\[
H_1 = \frac{A + A^*}{2}, \qquad H_2 = \frac{A - A^*}{2i}.
\]
Since $(V^\perp)^*=V^\perp$, also $A^*\in V^\perp$, so $H_1,H_2\in V^\perp\cap\Herm(\C^n)=W$. As $A = PAP$ we get $PH_1P = H_1$ and $PH_2P = H_2$, so $H_1 = H_2 = 0$ by \eqref{eq:PAP-W}, and $A = 0$.
\end{proof}

\begin{claim}\label{claim:converse}
If $\Ann_q(W)$ holds, then $V$ has no quantum $(n-q)$-clique.
\end{claim}

\begin{proof}
Let $P$ be any orthogonal projection of rank $n-q$, let $Q=I-P$, and let $K=\operatorname{Im} Q\in\Gr(q,n)$. By $\Ann_q(W)$ there is $0\neq H\in W$ with $K\subseteq\Ker H$, so $HQ=0$. Since $H$ is Hermitian, $QH=(HQ)^*=0$, hence $H=PHP\in P\Mn P$. As $H\in W\subseteq V^\perp$, Step~1 of the proof of Claim~\ref{claim:clique} (which holds for every projection $P$) gives $0\neq H\in(PVP)^\perp\cap P\Mn P$. Thus $PVP\neq P\Mn P$, and $P$ is not a quantum clique.
\end{proof}

By Claims~\ref{claim:clique} and~\ref{claim:converse}, $V$ has no quantum $(n-q)$-clique if and only if $\Ann_q(W)$ holds.
So from now on we assume $V$ has no quantum $(n-q)$-clique, and therefore $\Ann_q(W)$ holds.

\subsection{The incidence varieties $J_r$}\label{sec:incidence}

The condition $\Ann_q(W)$ says that every $K\in\Gr(q,n)$ is annihilated by some nonzero $H\in W$, so we study the set of all such pairs $(H,K)$. Define the full incidence set and its rank pieces
\begin{gather*}
J := \{(H,K) \in W \times \Gr(q,n) : HK = 0\},\\
J_{\le r} := \{(H,K)\in J : \rank H \le r\}, \\
J_{\ge r} := \{(H,K)\in J : \rank H \ge r\},
\end{gather*}
and
\[
J_r := J_{\le r}\cap J_{\ge r} = \{(H,K) \in W \times \Gr(q,n) : HK = 0,\ \rank H = r\},
\]

\noindent Define
\[
\pi : J_r \to \Gr(q,n),\ \ \pi(H,K) = K, \qquad \gamma : J_r \to W,\ \ \gamma(H,K) = H.
\]

\begin{lemma}\label{lem:semialg}
The sets $J$ and $J_{\le r}$ are real algebraic, and $J_{\ge r}$ and $J_r$ are semialgebraic.
\end{lemma}

\begin{proof}
Represent $K$ by its orthogonal projector $P_K$ as in Section~\ref{sec:grass}. The conditions
\[
H\in W, \qquad P_K^2=P_K, \qquad \Tr(P_K)=q, \qquad HP_K=0
\]
are real polynomial equations in the real and imaginary parts of the entries, so $J$ is algebraic. The condition $\rank H\le r$ is the vanishing of all $(r+1)\times(r+1)$ minors, so $J_{\le r}$ is algebraic. The condition $\rank H\ge r$ says that at least one $r\times r$ minor is nonzero, a finite disjunction of polynomial non-vanishing conditions, so $J_{\ge r}$ is semialgebraic, and so is $J_r=J_{\le r}\cap J_{\ge r}$.
\end{proof}

\begin{claim}
Some $\pi(J_r)$ is full-dimensional in $\Gr(q,n)$.
\end{claim}

\begin{proof}
By $\Ann_q(W)$, $\Gr(q,n) = \bigcup_{r=2}^{n-q} \pi(J_r)$. Each $\pi(J_r)$ is semialgebraic by Fact~\ref{fact:image} of Section~\ref{sec:semialg}, since $\pi$ is the coordinate projection $(H,P_K)\mapsto P_K$. The union $\bigcup_{r=2}^{n-q} \pi(J_r) = \Gr(q,n)$ is finite, so by Fact~\ref{fact:union} one of the images must be full-dimensional.
\end{proof}

\begin{claim}\label{claim:regular}
There is a smooth manifold $U \subseteq J_r$ and a point $(H,K) \in U$ at which
\[
d\pi_{(H,K)} : T_{(H,K)}U \to T_K\Gr(q,n)
\]
is surjective.
\end{claim}

\begin{proof}
Since $J_r$ is semialgebraic, it admits a stratification into a finite disjoint union of smooth manifolds $J_r = \bigsqcup_\alpha U_\alpha$. Since $J_r$ itself may not be a smooth manifold, tangent spaces are always taken on a smooth stratum: we write $T_{(H,K)}U_\alpha$, never $T_{(H,K)}J_r$. As the union is finite, some $U = U_\alpha$ has full-dimensional image under $\pi$. The map $\pi|_U$ is smooth and $\pi(U)$ has positive measure.

By Sard's theorem \cite[Theorem~10.7]{lee2003} the critical values of $\pi|_U$ have measure zero. A point outside $\pi(U)$ is a regular value only vacuously, since nothing lies over it; but $\pi(U)$ has positive measure, so it contains a regular value $K$ of $\pi|_U$ with a pair $(H,K)\in U$ over it. Hence we can choose $(H,K) \in U$ at which $d\pi$ is surjective. We call such $(H,K)$ a regular pair. Geometrically, every infinitesimal motion of $K$ in $\Gr(q,n)$ can then be accompanied by an infinitesimal motion of $H$ so that the pair stays in $U$ to first order.
\end{proof}

\begin{remark}
Recall that
\[
T_K\Gr(q,n) \cong \Hom(K, K^\perp), \qquad T_H W \cong W.
\]
So a tangent vector to $U$ at $(H,K)$ is a pair $(H',K')$, represented by a smooth curve $(H(t),K(t))\in U$ through $(H,K)$. By \eqref{eq:differential-curve},
\[
d\pi_{(H,K)}(H',K') = \left.\frac{d}{dt}\right|_{t=0} K(t) = K', \qquad d\gamma_{(H,K)}(H',K') = H'.
\]
Thus $d\pi$ forgets $H'$ and keeps the velocity of the moving subspace.
\end{remark}

\begin{definition}[Lift]
Since $d\pi_{(H,K)}$ is surjective, we will fix a right linear inverse $d\pi_{(H,K)}^{-1}$ of $d\pi_{(H,K)}$. The \emph{lift} of $K' \in \Hom(K,K^\perp)$ is
\[
\Lambda_{(H,K)}(K') := d\gamma_{(H,K)} \circ d\pi_{(H,K)}^{-1}(K') \in T_HW \cong W.
\]
\end{definition}

Take a smooth curve $(H(t),K(t)) \subseteq U$ with $H(0) = H$, $K(0) = K$, $H'(0) = H'$ and $K'(0) = K'$. Fix $u \in K$ and let $u(t)\in K(t)$ be the curve from Section~\ref{sec:grass}, with $u(0)=u$ and $u'(0)=K'u$. Since $H(t)K(t)=0$, we have $H(t)u(t)=0$ for all $t$. Differentiating at $t=0$ gives $H'u + HK'u = 0$. As $u\in K$ was arbitrary, for a regular pair and $H'=\Lambda_{(H,K)}(K')$,
\begin{equation}\label{eq:key}
H'|_K = -HK', \qquad\text{i.e.}\qquad \Lambda_{(H,K)}(K')|_K = -HK'.
\end{equation}

\subsection{$\dim W \ge q^2 + 2q\,r_{\min} + 1$}\label{sec:dimW}

We prove the following bound, which holds for any space of traceless Hermitian matrices with the annihilation property.

\begin{theorem}\label{thm:annbound}
Let $1\le q\le n-2$ and let $W\subseteq\Mn$ be a real subspace of traceless Hermitian matrices satisfying $\Ann_q(W)$. Let $r_{\min}=\min\{\rank H : 0\ne H\in W\}$. Then
\[
\dim_\R W \ \ge\ q^2 + 2q\,r_{\min} + 1.
\]
\end{theorem}

\begin{proof}[Proof of Theorem~\ref{thm:annbound}]
The constructions of Section~\ref{sec:incidence} use only that $W$ is a real space of traceless Hermitian matrices satisfying $\Ann_q(W)$, so they apply to this $W$. Fix a regular pair $(H,K)$ as in Claim~\ref{claim:regular} and let $r=\rank H$, so $r\ge r_{\min}$. We show $\dim_\R W\ge q^2+2rq+1$.

Consider
\[
P_{KK} : W \to \Herm(K), \qquad P_{KK}(H) = P_K H P_K|_K ,
\]
where $P_K$ is the orthogonal projection onto $K$. We bound $\dim \Ker P_{KK}$ and $\dim \Range P_{KK}$ separately.

\subsubsection{The image of $\Hom(K,R)$}
We first find a $2rq$-dimensional subspace of $W$ coming from tangent directions to the Grassmannian at $K$.
Let $R = \operatorname{Im} H$. Since $K \subset \Ker H$ and $\operatorname{Im} H = (\Ker H)^\perp$, we have $R \subset K^\perp$, so $\Hom(K,R) \subseteq \Hom(K,K^\perp)$. Since $H$ is injective on $R$, the restriction $\Lambda_{(H,K)}|_{\Hom(K,R)}$ is injective.
Here $\Hom(K,R)$ is the tangent space at $K$ to the Grassmannian of $q$-planes inside $R\oplus K$: since $R\perp K$, the orthogonal complement of $K$ in $R\oplus K$ is $R$, so \eqref{eq:tangent-grassmannian} applied in $R\oplus K$ gives $T_K\Gr(q,R\oplus K)\cong\Hom(K,R)$, of complex dimension $rq$ and real dimension $2rq$.
So
\[
\dim_\R \Lambda_{(H,K)}(\Hom(K,R)) = \dim_\R \Hom(K,R) = 2rq.
\]
Moreover, $\Lambda_{(H,K)}(\Hom(K,R)) \subseteq W$.
Since $H\neq 0$ is Hermitian and traceless, it has both a positive and a negative eigenvalue, so $r=\rank H\ge 2$.
\subsubsection{$\dim_\R \Ker P_{KK} \ge 2rq+1$}\label{sec:ker}

We show that this subspace, together with $H$ itself, lies in $\Ker P_{KK}$. First, $\Lambda_{(H,K)}(\Hom(K,R)) \subseteq \Ker P_{KK}$: for $K' \in \Hom(K,R)$, \eqref{eq:key} gives $\Lambda_{(H,K)}(K')|_K = -HK'$, so
\[
P_{KK}(\Lambda_{(H,K)}(K')) = P_K\,\Lambda_{(H,K)}(K')|_K = -P_K H K' = 0,
\]
since $\operatorname{Im} H = R \perp K$ gives $P_K H = 0$.
Also, $H \in \Ker P_{KK}$, since $HK = 0$ gives $P_K H P_K = 0$.
Moreover, $H \notin \Lambda_{(H,K)}(\Hom(K,R))$: if $\Lambda_{(H,K)}(K') = H$ for some $K' \in \Hom(K,R)$, restricting both sides to $K$ gives $-HK' = H|_K = 0$. Since $H$ is injective on $R$, $K' = 0$. But $\Lambda_{(H,K)}(0) = 0$ by linearity, while $H \neq 0$.
Therefore $\Ker P_{KK} \supseteq \Lambda_{(H,K)}(\Hom(K,R)) \oplus \Span_\R\{H\}$, and
\[
\dim_\R \Ker P_{KK} \ge 2rq + 1 \ge 4q + 1.
\]
\subsubsection{Range of $P_{KK}$}\label{sec:range}

We next show that $P_{KK}$ maps onto $\Herm(K)$. In this step we find a subspace $S_A \subseteq \Range P_{KK}$ by differentiating the incidence relation twice; Section~\ref{sec:SA} shows that $S_A = \Herm(K)$.

For a subspace $S\subseteq\C^n$ let $P_S$ denote the
orthogonal projection onto $S$, and define
\[
P_{RR}: W\to\Herm(R), \qquad
P_{RR}(X)=P_R X P_R|_R.
\]
Let $A:=P_{RR}(H)$ and $C(t)=P_{KK}(H(t))$.
Fix $K'\in\Hom(K,R)$ and take the smooth curve
$(H(t),K(t))$ of Section~\ref{sec:incidence} with
$H'(0)=\Lambda_{(H,K)}(K')$.
For any $u\in K$, let $u(t)\in K(t)$ be the curve from Section~\ref{sec:grass}, with $u(0)=u$ and $u'(0)=K'u$.
Since $H(t)$ annihilates $K(t)$, we have
\[
H(t)u(t)=0.
\]
Differentiating twice and evaluating at $t=0$ gives
\[
H''(0)u+2H'(0)K'u+Hu''(0)=0.
\]
Applying $P_K$ and using $P_KH=0$, we obtain
\[
P_KH''(0)u=-2P_KH'(0)K'u.
\]
As $u\in K$ was arbitrary,
\[
C''(0)=-2P_KH'(0)K'.
\]

By \eqref{eq:key}, $H'(0)|_K=-HK'$. Since $H'(0)$ is
Hermitian, taking adjoints gives
\[
P_KH'(0)=-K'^*H.
\]
Substituting into the expression for $C''(0)$,
\[
C''(0)=2K'^*HK'.
\]
Since $\operatorname{Im}K'\subseteq R$ and
$H|_R=A$, we conclude that
\[
C''(0)=2K'^*AK'.
\]

Since $H(t)\in W$ for all $t$ and $P_{KK}$ is linear,
$C(t)=P_{KK}(H(t))$ is a curve in $\Range P_{KK}$.
As $\Range P_{KK}$ is a finite-dimensional linear
subspace, the derivatives of $C(t)$ also belong to it.
Therefore, writing
\[
S_A := \Span_{\mathbb R}\{K'^*AK' : K'\in\Hom(K,R)\},
\]
we have $S_A \subseteq \Range P_{KK}$.
\subsubsection{$S_A = \Herm(K)$}\label{sec:SA}
We first show that for every rank-one positive semidefinite matrix $Q=vv^*$ and every $A\in \Herm(R)$ with a positive eigenvalue there exists $K' \in \Hom(K,R)$ with $Q=2K'^*AK'$.
By the spectral decomposition theorem, we can write $A=\sum_{i=1}^r \lambda_i v_iv_i^*$ such that $\{v_i\}$ form an orthonormal eigenbasis for $R$ and $\lambda_i \in \mathbb{R}$, ordered so that $\lambda_1 > 0$.
Let $K' = \dfrac{v_1v^*}{\sqrt{2 \lambda_1}}$. Then
\[
2K'^*AK' = \dfrac{1}{\lambda_1}\sum_{i=1}^r \lambda_i\, v\,(v_1^*v_i)(v_i^*v_1)\,v^* = \dfrac{1}{\lambda_1}\,\lambda_1 \|v_1\|^4\, vv^* = vv^* = Q
\]
Our $A = P_{RR}(H)$ satisfies this hypothesis. Since $R = \operatorname{Im} H$, $A$ is $H$ restricted to $R$, so $A \neq 0$ and $\Tr A = \Tr H = 0$. A nonzero traceless Hermitian matrix has a positive eigenvalue, since its eigenvalues are real, sum to $0$, and are not all $0$.

By the spectral decomposition theorem, any $Q \in \Herm(K)$ can be written as the real linear combination of rank-one positive semidefinite matrices, so $S_A = \Herm(K)$. Since $S_A \subseteq \Range P_{KK} \subseteq \Herm(K)$, we get $\dim_\R \Range P_{KK} = q^2$.
By rank--nullity, $\dim_\R W = \dim_\R \Range P_{KK} + \dim_\R \Ker P_{KK} \ge q^2 + 2rq + 1 \ge q^2 + 2q\,r_{\min} + 1$, which proves Theorem~\ref{thm:annbound}.
\end{proof}

\subsection{Conclusion}\label{sec:conclusion}

Every nonzero $H\in W$ is traceless, so it has both a positive and a negative eigenvalue and $r_{\min}\ge 2$. Theorem~\ref{thm:annbound} with $r_{\min}\ge 2$ gives $\dim_\R W \ge q^2 + 4q + 1$,
so by \eqref{eq:dimV}, $\dim_\C V = n^2-\dim_\R W \leq n^2-(q^2+4q+1)$ for a $V$ that does not admit a quantum $(n-q)$-clique.
Rewriting this expression to match Weaver's definition for $\Tup(n,k)$ we get that $\dim_\C V \leq 2(k-1)n-(k-1)^2+3$ for a $V$ that does not admit a quantum $(k+1)$-clique.
Combining this with Weaver's matching lower bound we get $\Tup(n,k) =2(k-1)n-(k-1)^2+3$. \qed

\begin{remark}[The codimension-one case]
Setting $q=1$, that is $k=n-2$, in Theorem~\ref{thm:main} gives, for every $n\ge 3,$
\[
\Tup(n,n-2) = n^2-6,
\]
so the largest dimension of an operator system in $\Mn$ with no quantum $(n-1)$-clique is $n^2-6$. In the proof, the kernel of $P_{KK}$ contributes at least $4q+1=5$ dimensions and its range contributes $q^2=1$, so the codimension is at least $6$, and Weaver's construction shows that $6$ is attained.
\end{remark}

\section{Quantum triangle-free operator systems}

A quantum triangle of an operator system is a quantum $3$-clique. Classically, Mantel's theorem \cite{mantel1907} says that a triangle-free graph on $n$ vertices has at most $\lfloor n^2/4\rfloor$ edges. Triangle-free operator systems were studied by Weaver \cite{weaver2025}, who gave triangle-free operator systems in $\Mn$ of dimension $2n+2$ and recalled the upper bound $\dim V < 104{,}976\,n$ from \cite{weaver2019}. Setting $k=2$ in Theorem~\ref{thm:main} (and, for $n=3$, the case $k=n-1$ of Remark~\ref{rem:trivial}) resolves the quantum analogue of the triangle-free problem: for every $n\ge 3$, the largest dimension of an operator system in $\Mn$ with no quantum triangle is
\[
\Tup(n,2) = 2n+2.
\]

\section{Open Questions}

\begin{enumerate}
    \item \emph{Extremal operator systems.} Weaver's construction shows that every operator system $V\supseteq V_Q$ of dimension $\Tup(n,k)$, with $Q$ a projection of rank $n-k+1=q+2$, has no quantum $(k+1)$-clique. We conjecture that these extremal systems are the only ones: if $\dim V=\Tup(n,k)$ and $V$ has no quantum $(k+1)$-clique, then $V\supseteq V_Q$ for some projection $Q$ of rank $q+2$. This would be the quantum analogue of the classical fact that the Tur\'an graph is the unique extremal graph \cite{turan1941}.
    \item \emph{Other fields.} The results of Bre\v{s}ar and \v{S}emrl \cite{bresar1999} and of Meshulam and \v{S}emrl \cite{meshulam2002} on locally linearly dependent operator spaces hold over arbitrary fields. Our argument uses the Hilbert--Schmidt inner product, Hermiticity, semialgebraic stratification and Sard's theorem, so it is specific to $\C$. Does the annihilation bound $\dim W\ge q^2+4q+1$, or an analogue of Theorem~\ref{thm:main}, hold over $\R$ or over other fields?
    \item \emph{Stability.} If $V$ has no quantum $(k+1)$-clique and $\dim V$ is close to $\Tup(n,k)$, must $V$ be close to an extremal system, for instance must it contain $V_Q$ up to a small-dimensional correction?
    \item \emph{Sharpness of Theorem~\ref{thm:annbound}.} For $r_{\min}=2$ the bound is attained: the Hermitian part of $V^\perp$ for an extremal $V$ has $\dim_\R W=q^2+4q+1$. Is $\dim_\R W\ge q^2+2q\,r_{\min}+1$ sharp for every value of $r_{\min}$, and if not, what is the correct dependence on $r_{\min}$?
    \item \emph{A non-Hermitian version.} Bre\v{s}ar and \v{S}emrl \cite{bresar1999} show that a locally linearly dependent space of dimension $d$ contains a nonzero operator of rank at most $d-1$. Is there a $q$-dimensional analogue for arbitrary matrix spaces: if $S\subseteq\Mn$ is a complex subspace such that every $q$-dimensional subspace of $\C^n$ is annihilated by a nonzero element of $S$, must $\dim_\C S\ge q\,r_{\min}(S)+1$? For $q=1$ this is the bound of Bre\v{s}ar and \v{S}emrl.
\end{enumerate}

\section*{Acknowledgments}
I am grateful to Michael Krebs for many valuable discussions and for his careful reading of earlier drafts. I thank Jos\'e Mijares for suggesting this problem, and Preksha Naik for helpful conversations. Part of this work was presented at the MAA Southern California--Nevada Section Fall 2026 Meeting.

\section*{Use of AI tools}
The author used generative AI tools during the preparation of the manuscript for language editing and for assistance in checking and reformulating parts of the exposition. All mathematical statements and proofs were independently verified by the author.

\providecommand{\bysame}{\leavevmode\hbox to3em{\hrulefill}\thinspace}
\providecommand{\MR}{\relax\ifhmode\unskip\space\fi MR }
\providecommand{\MRhref}[2]{%
  \href{http://www.ams.org/mathscinet-getitem?mr=#1}{#2}
}
\providecommand{\href}[2]{#2}

\end{document}